\documentclass[12pt, reqno, twoside, letterpaper]{amsart}

\usepackage{z-Paperstyle}

\newcommand{\rep}{\pi}
\newcommand{\rept}{\widetilde{\rep}}     
\newcommand{\LamP}{\Lambda_{\rep}}       
\newcommand{\GR}{\Gamma_{\R}}            
\newcommand{\Ram}{\Delta}                
\newcommand{\Sym}{\operatorname{Sym}}    
\newcommand{\LP}{\sL_{\rep}}             
\newcommand{\Lq}{\sL_q}                  
\newcommand{\Eq}{\sE_q}    
\newcommand{\gs}{\mathfrak{g}}          
\newcommand\KPC{\mathsf{K}_{\rep,\chi}}
\newcommand\kpc{\mathsf{k}_{\rep,\chi}}

\makeatletter
\patchcmd{\@settitle}{\uppercasenonmath\@title}{\boldmath\Large}{}{%
\GenericWarning{}{Title patch failed}}
\makeatother

\title[Dirichlet $L$-functions at zeros of automorphic
$L$-functions]{Linear independence of Dirichlet $L$-functions\\
at the zeros of an automorphic $L$-function on $\mathrm{GL}(n)$}

\author{William D. Banks}
\address{Department of Mathematics\\
University of Missouri\\
Columbia, MO 65211\\
USA}
\email{bankswd@missouri.edu}


\date{December 15, 2026}

\begin{document}

\begin{abstract}
Let $n\ge 2$, and let $\rep$ be a cuspidal automorphic
representation of $\mathrm{GL}(n)$ over $\Q$ with unitary central
character. We prove unconditionally that every nontrivial finite
linear combination of Dirichlet $L$-functions attached to distinct
primitive characters is nonvanishing at $\gg HT^{-1/2}$ of
the zeros $\rho=\beta+i\gamma$ of $L(s,\rep)$ with
$T-H<\gamma\le T$, counted with multiplicity.
This holds for all large $T$ and all $H$ satisfying
$T\,\er^{-C\sqrt{\log T}}\le H\le T/\log T$, where the constant
$C>0$ depends only on $n$. In particular, every such window contains
a zero of the $L$-function of each nontrivial symmetric power of
Ramanujan's cusp form that is not a zero of the Riemann zeta
function. The proof relies on an asymptotic formula for the twisted
discrete moment $\sum_\rho x^\rho L(\rho,\chi)$ over the zeros in
the window, whose main term depends on the integer $x$ only via the
value $\chi(x)$.
\end{abstract}

\maketitle


\section{Introduction and statement of results}
\label{sec:intro}

Distinct $L$-functions are not expected to share many zeros,
but few results of this kind are known. In this paper, we consider
the zeros of an automorphic $L$-function on $\mathrm{GL}(n)$, and we
study how often a Dirichlet $L$-function (or more generally, a linear
combination of Dirichlet $L$-functions) can vanish at those zeros. To
state our results, we introduce some notation.

Throughout the paper, $n\ge 2$ is a fixed integer, and $\rep$
denotes a cuspidal automorphic representation of $\mathrm{GL}(n)$
over $\Q$ with unitary central character. The standard
$L$-function of $\rep$ is defined in the half-plane $\sigma>1$ by the
absolutely convergent Dirichlet series
\[
L(s,\rep)\defeq\sum_{m\ge 1}\frac{\lambda_{\rep}(m)}{m^s}.
\]
It is well known that $L(s,\rep)$ extends to an entire function,
and that it satisfies a functional equation relating its values at $s$
to the values of $L(s,\rept)$ at $1-s$, where $\rept$ is the
contragredient of $\rep$ (see \eqref{eq:fe} below); in particular,
the critical line is $\sigma=\tfrac12$. When $n=2$, these are, up to a
shift of $s$ along the imaginary axis, the $L$-functions of the
primitive holomorphic cusp forms and of the primitive Maass cusp forms
of weight zero or one, of any level and nebentypus, with the Hecke
eigenvalues normalized so that the critical line is $\sigma=\tfrac12$.
Our primary example is Ramanujan's cusp form
\[
\Delta(z)\defeq\e(z)\prod_{m\ge 1}\big(1-\e(mz)\big)^{24}
=\sum_{m\ge 1}\tau(m)\e(mz)\qquad(\Im z>0),
\]
which is a holomorphic form of weight $12$ for the full modular
group; here and below, we write $\e(u)\defeq\er^{2\pi iu}$.
In this case, the coefficients are given by
$\lambda_{\rep}(m)=\tau(m)m^{-11/2}$, and we write $L(s,\Ram)$ for
the $L$-function. More generally, a theorem of Newton and
Thorne~\cite[Thm.\,A]{NT} shows that the symmetric power
$\Sym^{n-1}\Ram$ is a cuspidal automorphic representation of
$\mathrm{GL}(n)$ over $\Q$ for every $n\ge 2$ (note that
$\Sym^{1}\Ram$ corresponds to $\Delta$ itself), and thus we
have a natural example in every degree.

Next, let $\chi$ be a primitive Dirichlet character of modulus $q$,
and let
\[
L(s,\chi)\defeq\sum_{m\ge 1}\frac{\chi(m)}{m^s}
\]
be the associated Dirichlet $L$-function. We allow $q=1$, in which
case $\chi$ is the trivial character $\ind{}$, and
$L(s,\ind{})=\zeta(s)$ is the Riemann zeta function. Recall that
$L(s,\chi)$ is entire when $q>1$, whereas $\zeta(s)$ has a simple pole
at $s=1$. In either case, the functional equation \eqref{eq:FEchi}
below relates $L(s,\chi)$ to $L(1-s,\overline\chi)$.

We emphasize that the two $L$-functions play very different roles
in what follows. The function $L(s,\rep)$ supplies the zeros
$\rho=\beta+i\gamma$, and we are interested in the values taken by
$L(s,\chi)$ at those zeros. Our main result is the following.

\begin{theorem}\label{thm:unshared}
Let $n\ge 2$, let $\rep$ be a cuspidal automorphic
representation of $\mathrm{GL}(n)$ over $\Q$ with unitary central
character, let $\chi_1,\ldots,\chi_k$ be pairwise distinct
primitive Dirichlet characters, and let $a_1,\ldots,a_k\in\C$ be
not all zero. There is a constant $C>0$, depending only on
$n$, such that, for all sufficiently large $T$ and all $H$
satisfying
\be\label{eq:THrange}
T\,\er^{-C\sqrt{\log T}}\le H\le T/\log T,
\ee
the function
\[
F(s)\defeq\sum_{j=1}^k a_jL(s,\chi_j)
\]
is nonvanishing at $\gg HT^{-1/2}$ of the zeros
$\rho=\beta+i\gamma$ of $L(s,\rep)$ with $T-H<\gamma\le T$,
counted with multiplicity. The implied constant depends only on the
characters $\chi_j$ and the coefficients $a_j$.
\end{theorem}

Since any zero of $L(s,\rep)$ with ordinate in $(T-H,T]$ has
multiplicity $O_{\rep}(\log T)$ (see \S\ref{sec:Lpi}), it
follows that $F$ is nonvanishing at $\gg_{\rep,F}HT^{-1/2}/\log T$
distinct zeros in the window. Taking $k=1$, we see that for every
primitive Dirichlet character $\chi$, every sufficiently high window
of this type contains a zero of $L(s,\rep)$ that is \emph{not} a zero
of $L(s,\chi)$.

Theorem~\ref{thm:unshared} is a consequence of the following
asymptotic formula.

\begin{theorem}\label{thm:main}
Let $n\ge 2$, let $\rep$ be a cuspidal automorphic
representation of $\mathrm{GL}(n)$ over $\Q$ with unitary central
character, let $\chi$ be a primitive Dirichlet character, and let
$x\ge 10$ be an integer. There is a constant $C>0$, depending
only on $n$, such that
\be\label{eq:main}
\ssum{\rho=\beta+i\gamma\\T-H<\gamma\le T}
x^\rho L(\rho,\chi)
=\frac{n\,\chi(x)}{2\pi}\,H\log T
+O_{\rep,\chi,x}(H)
\ee
holds for all $T$ exceeding a bound that depends only on $\rep$,
$\chi$, and $x$, and for all $H$ satisfying \eqref{eq:THrange}. Here
the sum runs over the zeros $\rho$ of $L(s,\rep)$, each counted with
its multiplicity.
\end{theorem}

\begin{proof}[Proof of Theorem~\ref{thm:unshared}, assuming
Theorem~\ref{thm:main}]
Let $M$ be the least common multiple of the moduli of
$\chi_1,\ldots,\chi_k$, and put
\[
A(x)\defeq\sum_{j=1}^k a_j\chi_j(x)\qquad(x\in\Z).
\]
Note that $A(x)$ depends only on the residue class of $x$ modulo
$M$. The characters modulo $M$ induced by $\chi_1,\ldots,\chi_k$
are pairwise distinct, and so by the orthogonality relations we
have
\[
\sum_{x\in(\Z/M\Z)^\times}|A(x)|^2=\phi(M)\sum_{j=1}^k|a_j|^2>0.
\]
In particular, $A$ does not vanish on at least one reduced
residue class modulo $M$. Let $x$ be the least integer with
$x\ge 10$ and $A(x)\ne 0$, so that $x$ depends only on the
characters $\chi_j$ and the coefficients $a_j$. We now apply
Theorem~\ref{thm:main} with this $x$ and with $\chi=\chi_j$ for
each $j$; multiplying by $a_j$ and summing over $j$, we derive the
estimate
\be\label{eq:Fmoment}
\ssum{\rho=\beta+i\gamma\\T-H<\gamma\le T}
x^\rho F(\rho)
=\frac{n\,A(x)}{2\pi}\,H\log T+O(H)
\ee
for all sufficiently large $T$ and all $H$ satisfying
\eqref{eq:THrange}, where the implied constant depends only on $\rep$,
the characters $\chi_j$, and the coefficients $a_j$. Since $A(x)\ne 0$
and $n\ge 2$, it follows that the sum in \eqref{eq:Fmoment} has
absolute value at least $\tfrac{1}{2\pi}|A(x)|H\log T$ once $T$ is
large enough.

On the other hand, the only zeros that contribute to the sum are
those for which $F(\rho)\ne 0$, and no individual term can be very
large. To see this, observe that if $T$ is large, then every zero
$\rho=\beta+i\gamma$ in the sum satisfies $0\le\beta\le 1$ (see
\S\ref{sec:Lpi}) and $\tfrac12T<\gamma\le T$. Denoting by $q_j$
the modulus of $\chi_j$, the convexity bound \eqref{eq:convexity}
below gives
\[
x^\rho L(\rho,\chi_j)\ll x^\beta(q_jT)^{(1-\beta)/2}\log q_jT
\le\big(x+(q_jT)^{1/2}\big)\log q_jT
\]
for each $j$, and therefore
\[
x^\rho F(\rho)\ll T^{1/2}\log T,
\]
where the implied constant depends only on the characters $\chi_j$ and
the coefficients $a_j$. Comparing this bound with the lower bound
for the sum, we conclude that the number of zeros $\rho$ in the sum
with $F(\rho)\ne 0$, counted with multiplicity, is $\gg
HT^{-1/2}$, and the proof is complete.
\end{proof}

As an illustration of these results, we take $\rep$ to be the
symmetric power $\Sym^{n-1}\Ram$ of Ramanujan's cusp form, and we
take $\chi$ to be the trivial character~$\ind{}$. In this
situation, Theorem~\ref{thm:main} asserts that
\be\label{eq:Ramanujan}
\ssum{\rho=\beta+i\gamma\\T-H<\gamma\le T}
x^\rho\zeta(\rho)
=\frac{n}{2\pi}\,H\log T+O_{n,x}(H)
\ee
for every integer $x\ge 10$, where the sum runs over the zeros $\rho$
of $L(s,\Sym^{n-1}\Ram)$. Also, Theorem~\ref{thm:unshared}
implies that every sufficiently high window $T-H<\gamma\le T$, with
$H$ satisfying \eqref{eq:THrange}, contains a zero of
$L(s,\Sym^{n-1}\Ram)$ that is not a zero of $\zeta(s)$. In
particular, taking $n=2$, we see that every such window contains a
zero of $L(s,\Ram)$ that is not a zero of the zeta function.

\subsection{Remarks}\label{sec:remarks}

It is generally expected that the $L$-functions attached to
inequivalent cuspidal automorphic representations have at most
finitely many nontrivial zeros in common (see
Raghunathan~\cite{Raghunathan}), but very little has been proved in
this direction. When $n=2$, a result of
Booker~\cite[Cor.\,1.9]{Booker}, which extends earlier work of
Raghunathan~\cite{Raghunathan}, shows that there are infinitely many
zeros of $L(s,\chi)$ at which $L(s,\rep)$ vanishes to lower order; we
are not aware of any such result for $n\ge 3$. In the other direction,
there is a simple counting argument. Since $L(s,\rep)$ has about $n$
times as many zeros as $L(s,\chi)$ up to any given height (counted
with multiplicity), there must be infinitely many zeros of $L(s,\rep)$
at which $L(s,\chi)$ vanishes to lower order. However, neither of
these statements excludes the possibility that every zero of
$L(s,\rep)$ is also a zero of $L(s,\chi)$. Theorem~\ref{thm:unshared}
shows that this cannot happen. Moreover, the theorem produces zeros of
$L(s,\rep)$ that are not zeros of $L(s,\chi)$ in every window of the
type \eqref{eq:THrange}, and it allows $L(s,\chi)$ to be replaced by
an arbitrary nontrivial linear combination of such $L$-functions. We
mention that linear combinations of Dirichlet $L$-functions have also
been sampled at the zeros of $\zeta(s)$ (rather than those of
$L(s,\rep)$) by \c{C}i\c{c}ek, Gonek, and Kirila~\cite{CGK}, who
showed that almost all zeros of the zeta function are not zeros of the
linear combination; their result is conditional on the generalized
Riemann hypothesis and on two further hypotheses about the zeros of
the functions involved.

Our proof of Theorem~\ref{thm:main} is based on a method that goes
back to Gonek~\cite{Gonek}, who evaluated discrete mean values of the
Riemann zeta function and its derivatives, and to the work of Conrey,
Ghosh, and Gonek~\cite{ConGhoGon} on gaps between zeros. Assuming the
Riemann hypothesis, Fujii~\cite{Fujii_zetazeros} studied mean values
of $L(s,\chi)$ over the zeros of $\zeta(s)$, and he also obtained
asymptotic formulas for related sums over these zeros twisted by
$x^{i\gamma}$~\cite{Fujii_observationsII}. For two distinct primitive
Dirichlet characters $\chi_1$ and $\chi_2$, the sum of
$L(\rho,\chi_2)$ over the zeros $\rho$ of $L(s,\chi_1)$ with
$0<\gamma\le T$ was studied by Garunk\v stis, Kalpokas, and
Steuding~\cite{GKS} (see also~\cite{GK, LP}), and the twisted moment
over short windows was treated by the author and
Loftus~\cite{BanksLoftus}. The present paper can be viewed as a sequel
to~\cite{BanksLoftus}, in which the Dirichlet $L$-function that
supplies the zeros is replaced by an automorphic $L$-function of
higher degree. We also mention the work of Li~\cite{LiJ}, who used
moments of $L(\rho,\chi)$ weighted by Dirichlet polynomials, taken
over the zeros $\rho$ of $L(s,\rep)$ with $T\le\gamma\le 2T$, to
produce large values of $|L(\rho,\chi)|$ under the generalized Riemann
hypothesis.

It would be interesting to interchange the roles of the two
$L$-functions, but we have not been able to do this with our method.
If one considers the sum of $x^\rho L(\rho,\rep)$ over the zeros
$\rho$ of $L(s,\chi)$ with $T-H<\gamma\le T$, then the same contour
suggests a main term of the form $\frac{1}{2\pi}\lambda_{\rep}(x)H\log
T$. The difficulty is that the analytic conductor of $L(s,\rep)$ at
height $T$ has size $T^n$ rather than~$T$, and so
Lemma~\ref{lem:crucial} is no longer sufficient to control the
integral over the left edge of the contour. It appears that one would
need bounds for correlations of $\chi(m)\Lambda(m)$ with the
coefficients $\lambda_{\rep}$ over long ranges, and we do not pursue
this problem here.

Finally, we remark that the cuspidality of $\rep$ is essential for
Theorem~\ref{thm:main}. To see this, let $\psi$ be a primitive
Dirichlet character, and let $\rep_1$ be a cuspidal automorphic
representation of $\mathrm{GL}(n-1)$ over $\Q$ with unitary central
character (when $n=2$, we take $L(s,\rep_1)=L(s,\psi_1)$ for a
primitive Dirichlet character $\psi_1$). Suppose that $L(s,\rep)$
is replaced by the product $L(s,\rep_1)L(s,\psi)$, as for an
Eisenstein series, and take $\chi\defeq\psi$. Then only the zeros of
$L(s,\rep_1)$ contribute to the sum in \eqref{eq:main}. For $n\ge 3$,
Theorem~\ref{thm:main} (applied to $\rep_1$) shows that the main term
is $\tfrac{n-1}{2\pi}\chi(x)H\log T$, and the same is true for $n=2$
and $\psi_1\ne\psi$ by~\cite{BanksLoftus}. In either case, this is
smaller than the main term in Theorem~\ref{thm:main}. For $n=2$ and
$\psi_1=\psi$, the sum vanishes identically.

\subsection{Conventions}\label{sec:conventions}

Following Riemann, we write $s=\sigma+it$ with $\sigma,t\in\R$,
and $\rho=\beta+i\gamma$ always denotes a zero of $L(s,\rep)$. In
every sum over such zeros, each zero is counted with its multiplicity.
The letter $n$ is reserved for the degree of $\rep$, and $m$ denotes a
generic positive integer. The symbol $\pi$ plays two roles in this
paper. It denotes the representation wherever it appears as an
argument or a subscript, as in $L(s,\rep)$ and $\LamP$, and it
denotes the constant $3.14159\ldots$ everywhere else.

The symbols $\Lambda$ and $\phi$ denote the von Mangoldt function
and the Euler function, respectively, and $a*b$ is the
Dirichlet convolution of two arithmetical functions $a$ and $b$.

We use the symbols $\ll$, $\gg$, and $O$ with their usual meanings.
Any implied constants are absolute unless specified otherwise; any
dependence on other parameters is indicated by a subscript, as in
$\ll_{\rep}$ or $O_{\rep,\chi,x}$. Note that a constant that
depends on $\rep$ may also depend on $n$, since $\rep$
determines $n$. We write $A\asymp B$ to mean that $A\ll B\ll A$.

Estimates involving the complex variable $s$ are asserted only in the
half-plane $t\ge t_{\rep}$, where $t_{\rep}\ge 10$ is a threshold
depending only on $\rep$ (see \S\ref{sec:Lpi} for the
definition). This restriction is convenient as it keeps $s$ away
from poles of the gamma factors of $L(s,\rep)$.

\subsection{AI Declaration}\label{sec:AI}

The large language model Claude Fable 5.2 (Anthropic) was used in
this work. The method and the proof of Theorem~\ref{thm:main} for
$n=2$ are due to the author. With that proof as a blueprint, the
model drafted the extension to general $n$ and identified the
results from the literature that it requires. The model also
proposed and drafted the count of zeros in
Theorem~\ref{thm:unshared}, and it was used for literature
searches, proof checking, and revision of the exposition. The
author has checked every step of every argument and takes full
responsibility for the paper.

\section{Preliminaries}
\label{sec:prelim}

In this section, we collect various results that are needed
for our proof of Theorem~\ref{thm:main}. Most of this material is
standard. The estimates for $L(s,\chi)$ and $L(s,\rep)$ in
\S\ref{sec:estimates} and \S\ref{sec:Lpi} can be found in
the literature, and we simply give references. The bounds on prime
sums in \S\ref{sec:primes} are derived from known properties of
the Rankin--Selberg $L$-function of $\rep$ and its contragredient, and
from the prime number theorem for the character twists of~$\rep$.
The key ingredient in our argument is the short-interval bound of
Lemma~\ref{lem:crucial}, which is proved in \S\ref{sec:bounds}.

\subsection{Estimates with Dirichlet $L$-functions}
\label{sec:estimates}

Let $\chi$ be a fixed primitive character of modulus $q\ge 1$.
In this paper, we use the asymmetric version of the functional
equation (see~\cite[Cors.\,10.4, 10.9]{MontVau}), namely
\be\label{eq:FEchi}
L(s,\chi)=\cM_\chi(s)L(1-s,\overline\chi),
\ee
where $\cM_\chi$ is given by
\[
\cM_\chi(s)\defeq\epsilon\,2^s\pi^{s-1}q^{1/2-s}
\Gamma(1-s)\sin\tfrac{\pi}{2}(s+\kappa)
\]
with
\[
\kappa\defeq\begin{cases}
0&\quad\text{if $\chi(-1)=+1$},\\
1&\quad\text{if $\chi(-1)=-1$},
\end{cases}
\qquad\gs(\chi)\defeq
\sum_{a\in\Z/q\Z}\chi(a)\e(a/q),
\qquad\epsilon\defeq\frac{\gs(\chi)}{i^\kappa\sqrt{q}}.
\]

We also need the classical convexity bound
\be\label{eq:convexity}
L(s,\chi)
\ll
\log qt
\begin{cases}
1&\quad\text{if $\sigma\ge 1$},\\
(qt)^{(1-\sigma)/2}
&\quad\text{if $0\le\sigma\le 1$},\\
(qt)^{1/2-\sigma}
&\quad\text{if $\sigma\le 0$},
\end{cases}
\ee
which holds uniformly for $t\ge 10$ and $\sigma$ in any bounded
interval. This bound is well known. Indeed, the case $\sigma\ge 1$
is contained in~\cite[Cor.\,1.17, Lem.\,10.15]{MontVau}, the
case $\sigma\le 0$ then follows from the functional equation
\eqref{eq:FEchi} and Stirling's formula (see~\cite[Cors.\,10.5,
10.10]{MontVau}), and for $0\le\sigma\le 1$ one applies the
Phragm\'en--Lindel\"of principle~\cite[Thm.\,5.53]{IK}.

\subsection{The $L$-function of $\rep$}\label{sec:Lpi}

In this subsection, we recall some standard facts about
$L(s,\rep)$. Let $N$ denote the conductor of~$\rep$. In the
half-plane $\sigma>1$, the $L$-function of $\rep$ is given by an
absolutely convergent Euler product
\[
L(s,\rep)=\prod_p\prod_{j=1}^{n}
\big(1-\alpha_j(p)p^{-s}\big)^{-1}
\]
with certain complex numbers $\alpha_j(p)$ (see Jacquet and
Shalika~\cite[Thm.\,5.3]{JS}). By theorems of Luo, Rudnick, and
Sarnak~\cite[Thm.\,2]{LRS} (for $p\nmid N$) and of M\"uller and
Speh~\cite[Prop.\,3.3]{MS} (for $p\mid N$), for every prime $p$
one has
\be\label{eq:localbound}
|\alpha_j(p)|\le p^\theta\quad(1\le j\le n),
\qquad\text{where}\quad
\theta\defeq\tfrac12-\tfrac{1}{n^2+1}.
\ee
The precise value of $\theta$ is not important for our purposes;
in the sequel, we use only the fact that $\theta<\tfrac12$.

The function $\LamP$ is defined by the relation
\be\label{eq:lgdrvf}
-\frac{L'}{L}(s,\rep)=\sum_{m\ge 1}\frac{\LamP(m)}{m^s}.
\ee
More explicitly, for each prime power $p^k$ we have
\[
\LamP(p^k)=(\alpha_1(p)^k+\cdots+\alpha_n(p)^k)\log p,
\]
and $\LamP(m)=0$ if $m$ is not a prime power. Note that the
series \eqref{eq:lgdrvf} converges absolutely for $\sigma>1$ by
Lemma~\ref{lem:RS} below, and that \eqref{eq:localbound} implies the
pointwise bound
\be\label{eq:LamPbound}
\big|\LamP(m)\big|\le n\,m^\theta\Lambda(m)\qquad(m\in\N).
\ee
Since $\rep$ is unitary, the contragredient representation
$\rept$ has Dirichlet coefficients
$\overline{\lambda_{\rep}(m)}$, hence
$L(s,\rept)=\overline{L(\overline s,\rep)}$ and
$\Lambda_{\rept}(m)=\overline{\LamP(m)}$.

Next, we recall the functional equation. There are complex
numbers $\mu_1,\ldots,\mu_n$ that depend only on $\rep$ such that,
if we put
\[
\GR(s)\defeq\pi^{-s/2}\,\Gamma(\tfrac12s),\qquad
\gamma(s,\rep)\defeq\prod_{j=1}^{n}\GR(s+\mu_j),\qquad
\gamma(s,\rept)\defeq\prod_{j=1}^{n}\GR(s+\overline{\mu_j}),
\]
then the two completed $L$-functions
\[
\Lambda(s,\rep)\defeq N^{s/2}\gamma(s,\rep)L(s,\rep)
\mand
\Lambda(s,\rept)\defeq N^{s/2}\gamma(s,\rept)L(s,\rept)
\]
are entire and satisfy the functional equation
\be\label{eq:fe}
\Lambda(s,\rep)=\epsilon_{\rep}\,\Lambda(1-s,\rept)
\ee
with a complex number $\epsilon_{\rep}$ of absolute value one.
Moreover, all zeros of $\Lambda(s,\rep)$ lie in the strip
$0\le\sigma\le 1$. For these facts, we refer the reader to
Godement and Jacquet~\cite[Cor.\,13.8]{GJ} and to Iwaniec and
Kowalski~\cite[\S\S5.1, 5.12]{IK}.

We now put
\[
t_{\rep}\defeq 10+10\max_{1\le j\le n}|\mu_j|.
\]
Since the gamma function has no zeros, and every pole of
$\gamma(s,\rep)$ or of $\gamma(1-s,\rept)$ has imaginary part
$-\Im\mu_j$ for some $j$, it is clear that both factors are
holomorphic and nonvanishing in the \mbox{half-plane} $t\ge t_{\rep}$.
Consequently, in this half-plane, the zeros of $L(s,\rep)$
(regarded as a multiset) coincide with those of $\Lambda(s,\rep)$, and
by \eqref{eq:fe} they also coincide with the zeros of the function
$s\mapsto L(1-s,\rept)$. In particular, every zero
$\rho=\beta+i\gamma$ of $L(s,\rep)$ with $\gamma\ge t_{\rep}$
satisfies $0\le\beta\le 1$.

Taking logarithmic derivatives in \eqref{eq:fe}, we obtain the
relation
\be\label{eq:logderFE}
\frac{L'}{L}(1-s,\rept)=-\frac{L'}{L}(s,\rep)
-\log N-\sum_{j=1}^{n}\Big\{
\frac{\GR'}{\GR}(s+\mu_j)
+\frac{\GR'}{\GR}(1-s+\overline{\mu_j})
\Big\}.
\ee
To estimate the sum on the right side, we use the fact that
\[
\frac{\GR'}{\GR}(z)
=\tfrac12\log\frac{z}{2\pi}+O(|z|^{-1})
\]
holds uniformly for $|\arg z|\le\tfrac34\pi$ (this is a consequence of
Stirling's formula). For any $\sigma\in[-\tfrac12,2]$ and $t\ge
t_{\rep}$, the $2n$ arguments in \eqref{eq:logderFE} lie in this
sector and have absolute value $\asymp t$, and a short computation
shows that
\[
\log(s+\mu_j)
=\log t+\frac{\pi i}{2}+O_{\rep}(t^{-1}),
\qquad
\log(1-s+\overline{\mu_j})
=\log t-\frac{\pi i}{2}+O_{\rep}(t^{-1}).
\]
Inserting these estimates into \eqref{eq:logderFE}, we obtain
the uniform estimate
\be\label{eq:logderasymp}
\frac{L'}{L}(1-s,\rept)=-\frac{L'}{L}(s,\rep)
-n\log\frac{N^{1/n}\,t}{2\pi}
+O_{\rep}(t^{-1})\qquad(\sigma\in[-\tfrac12,2],~t\ge t_{\rep}).
\ee

We also need some information about the zeros of $L(s,\rep)$.
By~\cite[Prop.\,5.7]{IK}, the number of zeros $\rho=\beta+i\gamma$ of
$L(s,\rep)$ with $|\gamma-t|\le 1$ is $O_{\rep}(\log t)$, and we
have
\[
\frac{L'}{L}(s,\rep)
=\ssum{\rho\\|s-\rho|<1}\frac{1}{s-\rho}+O_{\rep}(\log t)
\qquad (\sigma\in[-\tfrac12,2]).
\]
Note that the terms in that proposition arising from the poles of
$\gamma(s,\rep)$ do not appear here, since no such pole lies
within distance one of a point $s$ with $t\ge t_{\rep}$. It
follows that every interval $(t,t+1]$ contains a point $t^\star$
whose distance from every ordinate $\gamma$ of a zero of $L(s,\rep)$
is $\gg_{\rep} 1/\log t$, and for any such $t^\star$ we have
\be\label{eq:logderbound}
\frac{L'}{L}(\sigma+it^\star,\rep)\llsym{\rep}(\log t)^2
\qquad (\sigma\in[-\tfrac12,2]).
\ee
Clearly, $L(s,\rep)\ne 0$ on the line $t=t^\star$.

\subsection{Prime sums}\label{sec:primes}

If the generalized Ramanujan conjecture is true, then
$|\alpha_j(p)|\le 1$ for every prime $p$ and every $j$, and
therefore $|\LamP(m)|\le n\,\Lambda(m)$ for all $m$. Since the
conjecture remains open, we use the next lemma, which shows
unconditionally that a bound of this strength holds on average.

\begin{lemma}\label{lem:RS}
We have
\[
\sum_{m\le u}\big|\LamP(m)\big|\llsym{\rep}u\qquad(u\ge 2).
\]
Consequently,
\[
\sum_{m\ge 1}\big|\LamP(m)\big|m^{-\sigma}
\llsym{\rep}(\sigma-1)^{-1}
\qquad(1<\sigma\le 2).
\]
\end{lemma}

\begin{proof}
Put $b(m)\defeq|\LamP(m)|^2/\Lambda(m)$ if $m$ is a prime
power, and $b(m)\defeq 0$ otherwise. The prime number theorem
for the Rankin--Selberg $L$-function of $\rep$ and $\rept$, in the
form given by Liu and Ye~\cite[Lem.\,5.2]{LiuYe}, asserts that
\be\label{eq:RSpnt}
\sum_{m\le u}b(m)\sim u\qquad(u\to\infty).
\ee
Here, $b(m)$ is the quantity denoted by $\Lambda(m)|a_{\rep}(m)|^2$
in~\cite{LiuYe}, where $\Lambda(m)a_{\rep}(m)=\LamP(m)$. For our
purposes, only the upper bound $\sum_{m\le u}b(m)\ll_{\rep} u$ is
needed. Since $|\LamP(m)|=b(m)^{1/2}\Lambda(m)^{1/2}$ for all~$m$,
the Cauchy--Schwarz inequality together with \eqref{eq:RSpnt} and
the Chebyshev bound gives
\[
\sum_{m\le u}|\LamP(m)|
\le\bigg(\sum_{m\le u}b(m)\bigg)^{1/2}
\bigg(\sum_{m\le u}\Lambda(m)\bigg)^{1/2}\llsym{\rep}u.
\]
The final assertion of the lemma follows by partial summation.
\end{proof}

We also need a prime number theorem for the character twists of
$\rep$. Specifically, we claim that there is a constant
$C_0\in(0,1]$, depending only on $n$, such that, for every Dirichlet
character $\psi$ of modulus $q$ (principal or not), we have
\be\label{eq:delaVP2}
\sum_{m\le u}\psi(m)\LamP(m)
\llsym{\rep,q}u\,\er^{-C_0\sqrt{\log u}}
\qquad(u\ge 2).
\ee
To prove this, we note that twisting $\rep$ by $|\det|^{i\tau}$ with
$\tau\in\R$ multiplies $\LamP(m)$ by $m^{-i\tau}$; hence, by partial
summation, we may assume that the central character of $\rep$ is
trivial on the positive reals. Let $\psi^\star$ be the primitive
character that induces $\psi$. The twist $\rep\otimes\psi^\star$ is a
cuspidal automorphic representation of $\mathrm{GL}(n)$ over $\Q$
with unitary central character, and its $L$-function is entire since
$n\ge 2$. By a theorem of Brumley~\cite[Thm.\,A.1]{Humphries}
(applied with the trivial representation of $\mathrm{GL}(1)$ as the
second factor), there is a constant $c>0$, depending only on $n$,
such that $L(s,\rep\otimes\psi^\star)$ has no zeros in the region
(5.39) of~\cite{IK}, except possibly for one real zero $\beta<1$.
Since the mean-square bound (5.48) of~\cite{IK} also holds (this
follows from \eqref{eq:RSpnt} applied to $\rep\otimes\psi^\star$),
the prime number theorem~\cite[Thm.\,5.13]{IK} applies in the form
(5.52) of~\cite{IK}, with the exponent $C_0=\min\{1,c/(2n^4)\}$ and
with no main term since $L(s,\rep\otimes\psi^\star)$ has no pole. If
the exceptional zero $\beta$ exists, then it depends only on $\rep$
and $q$, so its contribution $O(u^\beta)$ to (5.52) of~\cite{IK} is
admissible. This gives \eqref{eq:delaVP2} with
$\Lambda_{\rep\otimes\psi^\star}(m)$ in place of $\psi(m)\LamP(m)$.
Since these two functions agree whenever $\gcd(m,q)=1$, the sums
differ only in powers of primes dividing $q$, which contribute
$O_{n,q}(u^\theta\log u)$ by \eqref{eq:LamPbound} applied to
$\rep\otimes\psi^\star$.

\subsection{Bounds on certain sums}\label{sec:bounds}

The next lemma is the key to our treatment of the integral over
the left edge of the contour in the proof of
Theorem~\ref{thm:main}. It asserts that the function
$\kpc=\LamP*\chi$, twisted by an additive character of modulus $q\le
Q$, has sum $O_{\rep,Q}(\eta)$ over any sufficiently long interval
$(t-\eta,t]$. An analogous bound is given
in~\cite[Lem.\,2.3]{BanksLoftus} with a second Dirichlet character in
place of $\rep$, but in that setting one must assume that the two
characters are not induced by the same primitive character, for
otherwise the pole of the $L$-function of a principal character
produces a main term of size $\eta\log t$. In the present setting,
no such restriction is needed. Indeed, since every character twist of
$\rep$ is cuspidal with an entire $L$-function, there is no main
term in \eqref{eq:delaVP2}, and therefore the bound holds for
every $\chi$.

\begin{lemma}\label{lem:crucial}
There is a constant $C_1>0$, depending only on $n$, with the
following property. For every $Q\ge 1$ there is a number
$t_0=t_0(\rep,Q)$ such that, for every Dirichlet character $\chi$ of
modulus $q\le Q$, every $h\in\Z$, and all real numbers $t\ge t_0$
and $\eta$ with $t\,\er^{-C_1\sqrt{\log t}}\le\eta\le t$, the
function $\kpc\defeq\LamP*\chi$ satisfies
\be\label{eq:kk3}
\sum_{t-\eta<m\le t}\kpc(m)\e(-mh/q)\llsym{\rep,Q}\eta.
\ee
\end{lemma}

\begin{proof}
Let $C_0$ be the constant in \eqref{eq:delaVP2}, and put
$C_1\defeq\tfrac12C_0$. Since $C_1<C_0/\sqrt{2}$, we can choose $t_0$
so that, for all $t\ge t_0$, every $\eta$ in the range specified
in the lemma satisfies
\be\label{eq:range}
\eta\ge t(\log t)\,\er^{-C_0\sqrt{\frac12\log t}}
\mand\eta\ge\sqrt t.
\ee

Before turning to the proof of \eqref{eq:kk3}, we establish two
auxiliary estimates for sums of $\LamP$ weighted by a periodic
function. Let $\xi$ be a complex-valued function on $\Z$ of
period $q$ with $|\xi|\le q$. We claim that
\be\label{eq:perPNT}
\sum_{m\le v}\xi(m)\LamP(m)
\llsym{\rep,Q}u\,\er^{-C_0\sqrt{\log u}}
\qquad(0\le v\le u,~u\ge 2)
\ee
and
\be\label{eq:perM}
\sum_{m\le u}\frac{\xi(m)\LamP(m)}{m}
\llsym{\rep,Q}1\qquad(u\ge 1).
\ee
To prove these bounds, we observe that the function $\xi$ agrees
with $\sum_{\psi\bmod q}c_\psi\,\psi$ on the integers coprime to $q$,
where
\[
c_\psi\defeq\frac{1}{\phi(q)}\sum_{r\in(\Z/q\Z)^\times}
\xi(r)\overline\psi(r).
\]
Note that $|c_\psi|\le q$ for each $\psi$. Any integer $m\le v$
such that $\gcd(m,q)>1$ and $\LamP(m)\ne 0$ is a power of a prime
dividing $q$; there are $O_Q(\log v)$ such integers, and
each one satisfies $|\xi(m)\LamP(m)|\le nqv^\theta\log v$ by
\eqref{eq:LamPbound}. Therefore,
\[
\sum_{m\le v}\xi(m)\LamP(m)
=\sum_{\psi\bmod q}c_\psi\sum_{m\le v}\psi(m)\LamP(m)
+O_{n,Q}(v^\theta(\log v)^2)\qquad(v\ge 2),
\]
and thus \eqref{eq:delaVP2} yields \eqref{eq:perPNT} in the case
$u=v$. The general case follows at once since the sum vanishes
for $v<2$, and the function $u\,\er^{-C_0\sqrt{\log u}}$ is increasing
on $[2,\infty)$ (recall that $C_0\le 1$). Finally,
\eqref{eq:perM} follows from \eqref{eq:perPNT} by partial
summation.

We now turn to the proof of \eqref{eq:kk3}. Opening the
convolution, we have
\[
\sum_{t-\eta<m\le t}\kpc(m)\e(-mh/q)
=\ssum{a,b\in\N\\t-\eta<ab\le t}\LamP(a)\chi(b)\e(-abh/q)
=S_1+S_2,
\]
where $S_1$ is the contribution from terms with $b\le\sqrt t$,
and $S_2$ is the contribution from terms with $b>\sqrt t$.

First, we consider $S_1$. For each $b\le\sqrt t$, the sum over
$a$ in $S_1$ is the difference of the sums in \eqref{eq:perPNT} at
$v=t/b$ and at $v=(t-\eta)/b$, with the weight
$\xi(a)\defeq\e(-abh/q)$. Applying \eqref{eq:perPNT} with $u\defeq
t/b\ge\sqrt t$, we get
\[
S_1\llsym{\rep,Q}\sum_{b\le\sqrt t}\frac{t}{b}\,
\er^{-C_0\sqrt{\log(t/b)}}
\ll t(\log t)\,\er^{-C_0\sqrt{\frac12\log t}}\le\eta,
\]
where we have used \eqref{eq:range} in the last step.

Next, we consider $S_2$. Note that $a<\sqrt t$ for every term in
this sum. For any fixed $a$, the variable $b$ runs over the
integers in the half-open interval
\[
\big(\max\big\{(t-\eta)/a,\sqrt t\,\big\},t/a\big]
=a^{-1}\big(\max\big\{t-\eta,a\sqrt t\,\big\},t\big]
\eqdef\cI_a,
\]
whose length is
\[
|\cI_a|=\frac{w(a)}{a}\qquad\text{with}\quad
w(a)\defeq\min\{\eta,t-a\sqrt t\,\}.
\]
Since the function $b\mapsto\chi(b)\e(-abh/q)$ has period $q$ and
absolute value at most one, its sum over $\cI_a$ is equal to
$G(a)w(a)/(qa)+O(q)$, where
\[
G(a)\defeq\sum_{b\in\Z/q\Z}\chi(b)\e(-abh/q).
\]
Therefore,
\[
S_2=\frac{1}{q}\sum_{a<\sqrt t}\frac{G(a)\LamP(a)}{a}\,w(a)
+O\Big(q\sum_{a<\sqrt t}\big|\LamP(a)\big|\Big).
\]
By Lemma~\ref{lem:RS}, the error term here is $O_{\rep,Q}(\sqrt
t\,)$, which is acceptable in view of \eqref{eq:range}. To bound
the main term, we observe that $G$ has period $q$ and satisfies
$|G|\le q$, whereas $w$ is nonincreasing in $a$ on $[1,\sqrt t\,]$
with $0\le w\le\eta$. Using partial summation and \eqref{eq:perM}
with $\xi\defeq G$, we see that the main term is also
$O_{\rep,Q}(\eta)$, and this completes the proof of
\eqref{eq:kk3}.
\end{proof}

\subsection{The function $\cM_\chi(s)$}

The next result is a variant of a lemma of Conrey, Ghosh, and
Gonek~\cite[Lem.\,1]{ConGhoGon_simple}. The proof relies on
Stirling's formula and on a stationary phase estimate of
Gonek~\cite[Lem.\,2]{Gonek}, whose error term has a contribution from
each endpoint of the range of integration; we omit the details.
Roughly speaking, the integral in the lemma detects the condition
$qT_1<2\pi v\le qT_2$, up to an error that is small unless $2\pi v/q$
is close to $T_1$ or to~$T_2$.

\begin{lemma}\label{lem:ConGhoGon}
Let $\chi$ be a primitive character of modulus $q\ge 1$.
Uniformly for $v>0$ and $c\in[\tfrac{1}{10},2]$, we have
\[
\frac{1}{2\pi i}\int_{c+iT_1}^{c+iT_2}\cM_\chi(1-s)v^{-s}\dd s
=\gs(\chi)q^{-1}\e(-v/q)\cdot\ind{(qT_1,qT_2]}(2\pi v)+O(E)
\]
for $10<T_1<T_2\le 2T_1$, where
\[
E\defeq\frac{q^{c-1/2}}{v^c}
\bigg(T^{c-1/2}+\sum_{j=1}^{2}
\frac{T^{c+1/2}}{|T_j-2\pi v/q|+T^{1/2}}+1\bigg)
\qquad(T\defeq T_2).
\]
\end{lemma}

\section{Proof of Theorem~\ref{thm:main}}
\label{sec:proof}

\begin{proof}
Throughout the proof, $q$ denotes the modulus of $\chi$, and
we put $C\defeq\tfrac13C_0$, where $C_0$ is the constant in
\eqref{eq:delaVP2}. Note that $C<C_1$, where $C_1=\tfrac12C_0$ is
the constant in Lemma~\ref{lem:crucial}. Since $H\le T/\log T$, we
have
\[
T-H\ge\max\{t_{\rep},\tfrac12T\}
\]
once $T$ is large enough in terms of $\rep$, which we assume from now
on. In particular, every point $s$ considered below lies in the
region
\[
\cR_{\rep}\defeq\{s\in\C : t\ge t_{\rep}\},
\]
in which the estimates of \S\ref{sec:prelim} are available (see
\S\ref{sec:conventions}). We also put $T_1\defeq T-H$ and
$T_2\defeq T$, and we use the abbreviations
\[
\LP\defeq\log\frac{N^{1/n}\,T}{2\pi},\qquad
\Lq\defeq\log\frac{q T}{2\pi},\qquad
\Eq\defeq\Big(\frac{q T}{2\pi}\Big)^{1/\log x}
\]
throughout the proof.

Since the horizontal edges of our contour must avoid the zeros of
$L(s,\rep)$, we begin by adjusting the endpoints of the window.
By \eqref{eq:logderbound} and the remark following it, for each
$j\in\{1,2\}$ there is a number $T_j^\star\in(T_j,T_j+1]$, not the
ordinate of any zero of $L(s,\rep)$, for which
\be\label{eq:logderT}
\frac{L'}{L}(\sigma+iT_j^\star,\rep)
\llsym{\rep}\LP^2\qquad (\sigma\in[-\tfrac12,2]).
\ee
We claim that nothing is lost in passing to the new endpoints. To
see this, note that there are $O_{\rep}(\LP)$ zeros
$\rho=\beta+i\gamma$ of $L(s,\rep)$ with $T_j<\gamma\le
T_j^\star$, and every such zero has $0\le\beta\le 1$ and
$\gamma\le T+1$; thus, by \eqref{eq:convexity} we have
\[
x^\rho L(\rho,\chi)\ll x^\beta(qT)^{(1-\beta)/2}\Lq
\le\big(x+(qT)^{1/2}\big)\Lq.
\]
Consequently, replacing the window $(T_1,T_2]$ with
$(T_1^\star,T_2^\star]$ changes the left side of \eqref{eq:main} by
$O_{\rep,\chi,x}(T^{1/2}(\log T)^2)$, which is $O(H)$ for all large
$T$ by \eqref{eq:THrange}. On the right side, replacing $H$ with
$H^\star\defeq T_2^\star-T_1^\star$ changes the main term by
$O_{n}(\log T)$ since $|H^\star-H|\le 1$. Therefore, it suffices
to prove \eqref{eq:main} for the window $(T_1^\star,T_2^\star]$, with
$H^\star$ in place of $H$.

To simplify the notation, we drop the stars and write $T_1,T_2,H$
instead of $T_1^\star,T_2^\star,H^\star$ from now on. Thus, we
have $H=T_2-T_1$, the bound \eqref{eq:logderT} holds at the ordinates
$T_1$ and $T_2$, and for all large $T$,
\be\label{eq:newrange}
\tfrac12T\le T_1<T<T_2\le T+1
\mand
\tfrac12T\,\er^{-C\sqrt{\log T}}\le H\le\frac{2T}{\log T}.
\ee

Our main object of study is the function
\be\label{eq:Kdef}
\KPC(s)\defeq -\frac{L'}{L}(1-s,\rept)\cdot L(s,\chi),
\ee
which is meromorphic in the complex plane. We need to locate its
singularities in $\cR_{\rep}$. First, note that the factor
$L(s,\chi)$ is holomorphic there even when $\chi=\ind{}$, since the
point $s=1$ lies outside $\cR_{\rep}$. As we have seen in
\S\ref{sec:Lpi}, the entire function $s\mapsto L(1-s,\rept)$ has
the same zeros in $\cR_{\rep}$ as $L(s,\rep)$, with the same
multiplicities. Since the factor $-(L'/L)(1-s,\rept)$ is the
logarithmic derivative of that function, it has a simple pole with
residue $m_\rho$ at each zero $\rho$ of $L(s,\rep)$ of multiplicity
$m_\rho$, and no other singularity in $\cR_{\rep}$. Consequently, the
residue of $\KPC(s)x^s$ at $\rho$ is equal to $m_\rho\,x^\rho
L(\rho,\chi)$; in fact, this is true even if $L(\rho,\chi)=0$,
since the singularity is removable in that case.

Now let
\[
c\defeq 1+\frac{1}{\log x},
\]
and note that $1<c<\tfrac32$ since $x\ge 10$. Let $\cC$ be the
positively oriented rectangle with vertices $c+iT_1$, $c+iT_2$,
$1-c+iT_2$, and $1-c+iT_1$. Every zero $\rho=\beta+i\gamma$ of
$L(s,\rep)$ with $T_1<\gamma<T_2$ lies inside $\cC$ since
$0\le\beta\le 1$, and no zero lies on $\cC$ by our choice of $T_1$ and
$T_2$. By the residue theorem, it follows that
\[
\ssum{\rho=\beta+i\gamma\\T_1<\gamma\le T_2}x^\rho L(\rho,\chi)
=\frac{1}{2\pi i}\oint_\cC \KPC(s) x^s\dd s
=I_1+I_2+I_3+I_4,
\]
where
\[
I_1\defeq\frac{1}{2\pi i}\int_{c+iT_1}^{c+iT_2}\KPC(s) x^s\dd s,
\qquad
I_2\defeq\frac{1}{2\pi i}\int_{c+iT_2}^{1-c+iT_2}\KPC(s) x^s\dd s,
\]
\[
I_3\defeq\frac{1}{2\pi i}\int_{1-c+iT_2}^{1-c+iT_1}\KPC(s)x^s\dd s,
\qquad
I_4\defeq\frac{1}{2\pi i}\int_{1-c+iT_1}^{c+iT_1}\KPC(s) x^s\dd s.
\]
We estimate these four integrals separately.

\bigskip\noindent\textbf{Estimate for $I_1$.}
On the right edge of the contour, we have $s=c+it$ with
$T_1\le t\le T_2$, and
\[
\log\frac{N^{1/n}\,t}{2\pi}=\LP+O(HT^{-1})
\]
for such $t$ by \eqref{eq:newrange}. Using \eqref{eq:logderasymp}
and \eqref{eq:Kdef}, we get that
\be\label{eq:I1split}
I_1=\frac{1}{2\pi}\int_{T_1}^{T_2}
\Big\{\frac{L'}{L}(c+it,\rep)+n\,\LP+O_{\rep}(HT^{-1})\Big\}
L(c+it,\chi)\,x^{c+it}\dd t.
\ee
To handle the first two terms, which involve Dirichlet
series in $s=c+it$, we use the following simple observation. For
any complex numbers $a(m)$ such that $\sum_m|a(m)|m^{-c}$ converges,
we have
\be\label{eq:diag}
\frac{1}{2\pi}\int_{T_1}^{T_2}x^{c+it}
\sum_{m\in\N}\frac{a(m)}{m^{c+it}}\dd t
=\frac{H}{2\pi}\,a(x)
+O\bigg(x^2\sum_{m\in\N}\frac{|a(m)|}{m^c}\bigg).
\ee
Indeed, integrating term by term, we see that the term $m=x$
contributes $\tfrac{H}{2\pi}\,a(x)$, whereas for $m\ne x$ the
integral of $(x/m)^{it}$ over $[T_1,T_2]$ is at most $2/|\log(x/m)|\le
4x$ in absolute value since
$|\log(x/m)|\ge\log(1+x^{-1})\ge(2x)^{-1}$; the estimate
\eqref{eq:diag} follows since $x^c=\er x$.

For the first term in \eqref{eq:I1split}, we recall that
\be\label{eq:Dirseries}
\frac{L'}{L}(s,\rep)\cdot L(s,\chi)
=-\sum_{m\in\N}\frac{\kpc(m)}{m^s}\qquad(\sigma>1),
\ee
where $\kpc=\LamP*\chi$ as in Lemma~\ref{lem:crucial}. Note that,
by Lemma~\ref{lem:RS}, we have
\be\label{eq:ksum}
\sum_{m\in\N}\frac{|\kpc(m)|}{m^c}
\le\zeta(c)\sum_{m\in\N}\frac{|\LamP(m)|}{m^c}
\llsym{\rep}\frac{1}{(c-1)^2}=(\log x)^2.
\ee
Applying \eqref{eq:diag} with $a\defeq-\kpc$, we see that the
first term contributes
\[
-\frac{H}{2\pi}\,\kpc(x)+O_{\rep}\big(x^2(\log x)^2\big)
\llsym{\rep,x}H.
\]
For the second term, we apply \eqref{eq:diag} with
$a\defeq n\,\LP\,\chi$. Since
\[
\sum_{m\in\N}\frac{|a(m)|}{m^c}\le n\,\LP\,\zeta(c)
\llsym{n}\LP\log x,
\]
the contribution from this term is
\[
\frac{n\,\chi(x)}{2\pi}\,H\LP+O_n(x^2\log x\cdot\LP)
=\frac{n\,\chi(x)}{2\pi}\,H\log T+O_{\rep,x}(H),
\]
where we have used the fact that $\LP=\log T+O_{\rep}(1)$. Finally,
taking into account the bounds $|L(c+it,\chi)|\le\zeta(c)\ll\log x$
and $H\le 2T/\log T$, we see that the third term contributes
\[
\llsym{\rep}\frac{H}{T}\cdot x\log x\cdot H\llsym{x}H.
\]
Putting everything together, we obtain the estimate
\be\label{eq:I1result}
I_1=\frac{n\,\chi(x)}{2\pi}\,H\log T+O_{\rep,x}(H).
\ee

\bigskip\noindent\textbf{Bounds for $I_2$ and $I_4$.}
These integrals are easily bounded. The horizontal edges consist
of the points $s=\sigma+iT_j$ with $1-c\le\sigma\le c$, where $j=2$
for $I_2$ and $j=1$ for $I_4$. For any such point,
$(L'/L)(1-s,\rept)$ is the complex conjugate of
$(L'/L)(1-\sigma+iT_j,\rep)$, since $L(s,\rept)=\overline{L(\overline
s,\rep)}$. As $1-\sigma\in[1-c,c]\subset[-\tfrac12,2]$, the bound
\eqref{eq:logderT} applies, and we get that
\[
\KPC(s)x^s\llsym{\rep}\LP^2\,
\big|L(\sigma+iT_j,\chi)\big|\,x^\sigma.
\]
To bound the right side, we use \eqref{eq:convexity} and
\eqref{eq:newrange}, and we consider three ranges of $\sigma$
separately. For $1\le\sigma\le c$ we have $L(s,\chi)\ll\Lq$ and
$x^\sigma\le\er x$; for $0\le\sigma\le 1$ we have
$L(s,\chi)x^\sigma\ll(x+(qT)^{1/2})\Lq$; and for $1-c\le\sigma\le
0$ we have $x^\sigma\le 1$ and
$L(s,\chi)\ll(qT)^{c-1/2}\Lq\ll(qT)^{1/2}\,\Eq\Lq$. Since both edges
have length less than two, it follows that
\[
I_2,I_4\llsym{\rep}\big(x+(qT)^{1/2}\,\Eq\big)\LP^2\Lq.
\]
Finally, since $1/\log x<0.44$ for $x\ge 10$, we have
$\Eq\ll_{\chi}T^{0.44}$, and therefore
\be\label{eq:I2result}
I_2\llsym{\rep,\chi,x}T^{0.95}\ll H
\mand
I_4\llsym{\rep,\chi,x}T^{0.95}\ll H
\ee
in view of \eqref{eq:newrange}.

\bigskip\noindent\textbf{Bound for $I_3$.}
The integral over the left edge is the most delicate, and this is
where Lemma~\ref{lem:crucial} is needed. Parametrizing the left edge
of the contour by $s=1-c+it$, we have
\[
I_3=\frac{1}{2\pi}\int_{T_1}^{T_2}
\frac{L'}{L}(c-it,\rept)\,L(1-c+it,\chi)\,x^{1-c+it}\dd t.
\]
Our aim is to express the integrand in terms of the product
$(L'/L)(w,\rep)L(w,\chi)$ with $w\defeq c+it$, since that product is
given by the Dirichlet series \eqref{eq:Dirseries}. To do this,
we first pass to the complex conjugate. Since
$L(s,\rept)=\overline{L(\overline s,\rep)}$, we have
\[
\overline{I_3}=\frac{1}{2\pi}\int_{T_1}^{T_2}
\frac{L'}{L}(w,\rep)\,L(1-w,\overline\chi)\,x^{1-w}\dd t
\qquad(w=c+it).
\]
Next, the functional equation \eqref{eq:FEchi} for
$\overline\chi$ gives
$L(1-w,\overline\chi)=\cM_{\overline\chi}(1-w)L(w,\chi)$. Inserting
this relation and expanding by \eqref{eq:Dirseries}, we see that
the integrand is equal to
\[
-x\,\cM_{\overline\chi}(1-w)
\sum_{m\in\N}\frac{\kpc(m)}{(mx)^w}.
\]
Since $\cM_{\overline\chi}(1-w)$ is bounded along the path, the
sum and the integral can be interchanged by \eqref{eq:ksum}, and
thus we obtain
\[
\overline{I_3}=-x\sum_{m\in\N}\kpc(m)\cdot\frac{1}{2\pi i}
\int_{c+iT_1}^{c+iT_2}\cM_{\overline\chi}(1-w)(mx)^{-w}\dd w.
\]

Each of the integrals above can be evaluated using
Lemma~\ref{lem:ConGhoGon}, applied with $\overline\chi$ in place of
$\chi$ and with $v\defeq mx$; note that the condition
$10<T_1<T_2\le 2T_1$ of the lemma holds for all large~$T$ by
\eqref{eq:newrange} since $T_2=T_1+H$. The main term in the lemma is
present precisely when $qT_1<2\pi mx\le qT_2$, that is, when
$\tau-\eta<m\le\tau$, where
\[
\tau\defeq\frac{qT_2}{2\pi x}\mand\eta\defeq\frac{qH}{2\pi x}.
\]
Since $T_2\asymp T$, it follows that
\be\label{eq:I3split}
\overline{I_3}=M+O(E_1+E_2),
\ee
where
\[
M\defeq-\frac{x\,\gs(\overline\chi)}{q}
\sum_{\tau-\eta<m\le\tau}\kpc(m)\e(-mx/q)
\]
and
\dalign{
E_1&\defeq x\sum_{m\in\N}\big|\kpc(m)\big|
\frac{(qT)^{c-1/2}}{(mx)^c},\\
E_2&\defeq x\sum_{m\in\N}\big|\kpc(m)\big|
\frac{(qT)^{c-1/2}}{(mx)^c}
\sum_{j=1}^{2}\frac{T}{|T_j-2\pi mx/q|+T^{1/2}}.
}

We begin with $M$. The sum in $M$ is of the type considered in
Lemma~\ref{lem:crucial}, which we apply with $h\defeq x$,
$t\defeq\tau$, and $Q\defeq q$. We must check that the hypotheses
of the lemma are met when $T$ is large. Clearly, $\tau\to\infty$ as
$T\to\infty$, and we have $\eta\le\tau$ since $H\le T_2$.
Moreover, \eqref{eq:newrange} gives
\[
\frac{\eta}{\tau}=\frac{H}{T_2}
\ge\tfrac13\,\er^{-C\sqrt{\log T}}
\ge\er^{-C_1\sqrt{\log\tau}},
\]
because $C<C_1$ and $\log\tau=\log T+O_{\chi,x}(1)$. Hence, the
sum in $M$ is $O_{\rep,\chi}(\eta)$ by \eqref{eq:kk3}, and since
$|\gs(\overline\chi)|=\sqrt q$, we conclude that
\be\label{eq:Mbound}
M\llsym{\rep,\chi}H.
\ee

It remains to bound the error terms $E_1$ and $E_2$. Writing
\[
W_j(m)\defeq\frac{T}{|T_j-2\pi mx/q|+T^{1/2}}
\quad(j\in\{1,2\})
\mand
W(m)\defeq W_1(m)+W_2(m),
\]
we have
\be\label{eq:E12}
E_1+E_2=\frac{(qT)^{c-1/2}}{x^{c-1}}
\sum_{m\in\N}\frac{|\kpc(m)|}{m^c}\,\big(1+W(m)\big).
\ee
Let $\cN$ be the set of $m\in\N$ for which $|T_j-2\pi
mx/q|\le\tfrac14T$ for at least one $j\in\{1,2\}$. For $m\notin\cN$ we
have $W(m)\le 8$, and therefore, by \eqref{eq:ksum}, such
integers contribute $O_{\rep}((\log x)^2)$ to the sum in
\eqref{eq:E12}.

The integers in $\cN$ require more care, and for these we use the
pointwise bound
\[
\big|\kpc(m)\big|\le\sum_{a\mid m}|\LamP(a)|
\le n\,m^\theta\sum_{a\mid m}\Lambda(a)=n\,m^\theta\log m
\qquad(m\in\N),
\]
which follows from \eqref{eq:LamPbound}. Since every $m\in\cN$
satisfies $m\asymp qT/x$ by \eqref{eq:newrange}, we have
\[
\frac{|\kpc(m)|}{m^c}\llsym{n}\Big(\frac{qT}{x}\Big)^{\theta-c}\Lq
\qquad(m\in\cN).
\]
Moreover, $W(m)\ge 1$ for $m\in\cN$, and since $T_2-T_1=H\le\tfrac34T$
for all large $T$, every $m\in\cN$ satisfies $|T_j-2\pi mx/q|\le T$
for both $j$. Now, for each $j\in\{1,2\}$ and each integer
$\ell\ge 0$, there are at most $q/x+2$ integers $m$ for
which $\ell\le|T_j-2\pi mx/q|<\ell+1$, and $W_j(m)\le
T/(\ell+T^{1/2})$ for every such $m$. Consequently,
\[
\sum_{m\in\cN}\big(1+W(m)\big)\le 2\sum_{m\in\cN}W(m)
\le 4\Big(\frac{q}{x}+2\Big)\sum_{0\le\ell\le T}
\frac{T}{\ell+T^{1/2}}\llsym{\chi}T\log T.
\]
Inserting these bounds into \eqref{eq:E12}, we get that
\[
E_1+E_2\llsym{\rep,\chi}(qT)^{c-1/2}(\log x)^2
+x^{1-\theta}(qT)^{\theta-1/2}\,T\,\Lq\log T.
\]
The first term on the right side is $O_{\chi,x}(T^{0.95})$ since
\[
(qT)^{c-1/2}\ll(qT)^{1/2}\,\Eq
\mand
\Eq\llsym{\chi}T^{0.44},
\]
and the second term is $O_{\chi,x}(T^{1/2+\theta}(\log T)^2)$. As
$\theta<\tfrac12$, we conclude from \eqref{eq:newrange} that
\be\label{eq:E12bound}
E_1+E_2\llsym{\rep,\chi,x}H.
\ee

Combining \eqref{eq:I3split}, \eqref{eq:Mbound}, and
\eqref{eq:E12bound}, and recalling that
$|I_3|=|\overline{I_3}|$, we see that
\be\label{eq:I3result}
I_3\llsym{\rep,\chi,x}H.
\ee
Finally, combining \eqref{eq:I1result}, \eqref{eq:I2result}, and
\eqref{eq:I3result}, we obtain \eqref{eq:main} for the adjusted
window. As we have seen at the beginning of the proof, this
is enough to prove the theorem.
\end{proof}

\section*{Acknowledgments}

The author thanks the Max Planck Institute for Mathematics in Bonn
for its warm hospitality and support during the preparation of this
paper.

\end{document}